\documentclass[11pt,a4paper]{article}
\usepackage{amsmath,amssymb,amsthm}
\usepackage{tikz}
\usepackage{float}
\usepackage[hidelinks,bookmarks=false]{hyperref}

\newtheorem{theorem}{Theorem}
\newtheorem{proposition}{Proposition}
\newtheorem{lemma}{Lemma}
\newtheorem{corollary}{Corollary}

\title{A recursive construction of strongly regular graphs of Latin square type with two orthogonal spreads}
\author{Mikhail P. Golubyatnikov}
\date{}

\begin{document}
\maketitle
\vspace{-2.9em}
\begin{center}
	\small
	\textsuperscript{1}Krasovskii Institute of Mathematics and Mechanics UB RAS,\\
	16 S.~Kovalevskaya Str., Yekaterinburg, 620077, Russia\\
	\textsuperscript{2}Ural Mathematical Center, 16 S.~Kovalevskaya Str.,
	Yekaterinburg, 620077, Russia\\
	\textsuperscript{3}Ural Federal University named after the First President of
	Russia B.~N.~Yeltsin, Yekaterinburg, Russia\\[3pt]
	Email: \texttt{mike\_ru1@mail.ru}
\end{center}
\vspace{0.15em}

\begin{abstract}
We give a recursive construction of strongly regular graphs of Latin square type with two orthogonal spreads. In these graphs, every pair of distinct vertices has the same number of common neighbors. The construction uses a Butson Hadamard matrix and a partition of the edges of a complete graph into stars of equal size. Each step produces a larger graph of the same type. The vertices of the larger graph split into induced copies of the base graph. Deleting the edges of one spread and then those of the other gives two further strongly regular graphs. For the complete graph on four vertices, we vary the Latin square of order six and the assignment of the matrix entries. After both deletions, we obtain $9939$ pairwise non-isomorphic graphs with parameters $(576,230,94,90)$.
\end{abstract}



\section{Introduction}

Suppose that the vertices of a strongly regular graph occupy the cells of an $n\times n$ array and that distinct cells in the same row or column are adjacent. The rows and the columns each partition the vertices into cliques of size $n$. These partitions are \emph{orthogonal spreads} because each row $C$ and column $D$ satisfy $|C\cap D|=1$. We ask how to embed the given graph as an induced subgraph of a larger strongly regular graph with two orthogonal spreads.

For integers $N\ge2$ and $1\le c\le N$, write
\[
 L_c(N)=\bigl(N^2,\,c(N-1),\,N+c(c-3),\,c(c-1)\bigr).
\]
The entries give, respectively, the number of vertices, the degree, the number of common neighbors of an adjacent pair, and the number of common neighbors of a nonadjacent pair. These are the parameters of \emph{Latin square type} \cite{BvM}. In particular, for even $N$ and $c=N/2$, each pair of distinct vertices has $N(N-2)/4$ common neighbors.

The two spreads of $\Delta$ label its vertices by cells $(i,j)$ to which we assign the entries $H_{ij}$. A third input $\mathcal S$ partitions the edges of a complete graph into stars of equal size. Such a partition always exists, and in Section~\ref{sec:stars} we will provide an explicit construction of it.

Theorem~\ref{thm:main} embeds $\Delta$ in a larger graph for every such $\mathcal S$. Theorem~\ref{thm:iterate} gives a matrix for the next step and allows a new choice of partition. We prove these two theorems in Sections~\ref{sec:construction} and~\ref{sec:iteration}.

\begin{theorem}\label{thm:main}
Let $n\ge 4$ be even and let $a\ge 1$ be an integer. Suppose that $\Delta$ is a graph with parameters $L_{n/2}(n)$ and two orthogonal spreads, and let $H\in\mathrm{BH}(n,2^a)$. For $d\ge\max\{2,a\}$, put $h=2^d$, $m=2^{a-1}$ and $N=hn$, and let $\mathcal S$ be any $m$-star partition of $K_U$ with $U=\mathbb F_h$. Then there exists a graph $\Gamma=\Gamma(\Delta,H,\mathcal S)$ with parameters $L_{N/2}(N)$ and two orthogonal spreads. Its vertices split into $h^2$ induced copies of $\Delta$.
\end{theorem}

\begin{theorem}\label{thm:iterate}
Let $\Delta,H,n,a,h,m,U$ be as in Theorem~\ref{thm:main}. For $j\ge0$, put $n_j=h^jn$ and let $\mathcal S_j$ be any $m$-star partition of $K_U$. Starting from $\Delta_0=\Delta$ and $H_0=H$, the construction gives graphs $\Delta_{j+1}=\Gamma(\Delta_j,H_j,\mathcal S_j)$ and matrices $H_{j+1}$. Each $\Delta_j$ has parameters $L_{n_j/2}(n_j)$ and two orthogonal spreads, and $\Delta_{j+1}$ contains an induced copy of $\Delta_j$. Each $H_j\in\mathrm{BH}(n_j,2^a)$.
\end{theorem}

Bose obtained graphs with parameters $L_c(N)$ from the rows, columns and symbol classes of $c-2$ mutually orthogonal Latin squares \cite[Section~11]{Bose}. McKay, Meynert and Myrvold enumerated Latin squares, quasigroups and loops of small order \cite{MMM}. Haemers and Tonchev studied partitions of strongly regular graphs into cliques whose size equals Delsarte's bound \cite{HT}. For $2\le c<N$, deleting the edges of one spread in a graph with parameters $L_c(N)$ gives parameters $L_{c-1}(N)$. This implication follows from a result of Brouwer and Haemers applied to the complement \cite[Proposition~9.1.7]{BH}. Soicher determined the new degree and the number of common neighbors for an adjacent pair under weaker hypotheses \cite[Theorem~6.1]{Soicher}.

Hadamard matrices give another construction for $c=N/2$. Goethals and Seidel used symmetric Hadamard matrices with constant diagonal and constant row sum \cite[Section~4]{GS}. Bonato, Holzmann and Kharaghani used matrices $M=(M_{ij})$ partitioned into square submatrices with $M_{ii}=J$ and $M_{ij}\mathbf1=0$ for $i\ne j$ \cite[Section~2]{BHK}. Butson introduced Hadamard matrices whose entries are roots of unity \cite{Butson}. Egan and \'{O} Cath\'{a}in studied ways to replace their entries by matrices, including Turyn's construction over the fourth roots of unity \cite{EO}. \'{O} Cath\'{a}in and Swartz gave replacements that preserve products and conjugate transposes \cite{OS}.

The general criterion for partitioning a complete graph into stars of a given size is due to Yamamoto et al.\ \cite{Yamamoto}. Tarsi obtained a criterion for complete multigraphs \cite{Tarsi}. Caay and Maza studied partitions in which the stars have distinct centers \cite[Theorem~3.3]{CM}. In our construction, however, several stars may have the same center.

Recently, Kova\v{l} \cite{Koval} constructed strongly regular graphs with parameters $L_{N/2-1}(N)$ by deleting two orthogonal spreads from graphs with parameters $L_{N/2+1}(N)$ obtained from symmetric Bush-type Hadamard matrices. Our construction instead produces graphs with parameters $L_{N/2}(N)$ that already contain two orthogonal spreads, allowing one further deletion.

For $n=6$ and $h=4$, deleting the row edges gives strongly regular graphs with parameters $(576,253,112,110)$ that contain a spread. Deleting the column edges as well establishes the existence of strongly regular graphs with the previously open parameters $(576,230,94,90)$.

In Section~\ref{sec:examples}, we enumerate the graphs obtained after both deletions up to isomorphism for a fixed star partition, varying the base graph and the assignment of the Hadamard matrix entries. We also determine the orders of their full automorphism groups.

\section{Preliminaries}\label{sec:background}

For a positive integer $N$, put $[N]=\{0,\ldots,N-1\}$. For a finite set $Y$, write $\binom{Y}{2}=\{\{x,y\}:x,y\in Y,\ x\ne y\}$. All graphs are finite and undirected. A graph $\Gamma=(V,E)$ has $E\subseteq\binom{V}{2}$, and $x\sim y$ means $\{x,y\}\in E$. Write $A(\Gamma)=(A_{xy})_{x,y\in V}$ for the adjacency matrix of $\Gamma$, where $A_{xy}=1$ if $x\sim y$ and $A_{xy}=0$ otherwise. We write $A$ when the graph is clear. The neighbors of $x$ form the set $\Gamma(x)=\{y\in V:A_{xy}=1\}$. A graph on $v=|V|$ vertices is \emph{strongly regular} with parameters $(v,k,\lambda,\mu)$ if every vertex has degree $|\Gamma(x)|=k$, where $0<k<v-1$, and every pair of distinct vertices satisfies
\[
 |\Gamma(x)\cap\Gamma(y)|=
 \begin{cases}
 \lambda,&x\sim y,\\
 \mu,&x\not\sim y.
 \end{cases}
\]
We allow $\mu=0$. In that case every connected component is a clique, since nonadjacent vertices have no common neighbor. In particular, a graph with parameters $L_1(N)$ is the union of $N$ cliques of size $N$.

For $Y\subseteq V$, the induced graph is $\Gamma[Y]=(Y,E\cap\binom{Y}{2})$. Two graphs on $V,V'$ with adjacency matrices $A,A'$ are isomorphic if there is a bijection $\phi:V\to V'$ with $A'_{\phi(x),\phi(y)}=A_{xy}$ for every $x,y\in V$. Under composition, the isomorphisms from $\Gamma$ to itself form its automorphism group $\mathrm{Aut}(\Gamma)=\{\phi:\Gamma\to\Gamma\mid\phi\text{ is an isomorphism}\}$.

A set $C\subseteq V$ is a clique if $\binom{C}{2}\subseteq E$. For parameters $L_c(N)$, a \emph{spread} is a family $\mathcal R=\{C_i:i\in[N]\}$ of cliques with $|C_i|=N$ and $V=\bigsqcup_{i\in[N]}C_i$. Two spreads $\mathcal R,\mathcal C$ are \emph{orthogonal} if $|C\cap D|=1$ for every $C\in\mathcal R$ and $D\in\mathcal C$. Writing $\mathcal C=\{D_j:j\in[N]\}$, define $x_{ij}$ by $\{x_{ij}\}=C_i\cap D_j$. The bijection $(i,j)\mapsto x_{ij}$ identifies $V$ with $[N]^2$. The cliques of the two spreads are then the rows $\{i\}\times[N]$ and the columns $[N]\times\{j\}$.

For the Latin square construction, take maps $f_r:[N]^2\to[N]$, $1\le r\le c$, with $2\le c<N$, $f_1(i,j)=i$ and $f_2(i,j)=j$. Require $x\mapsto(f_r(x),f_s(x))$ to be a bijection onto $[N]^2$ for every $r\ne s$. For $r\ge3$ each array $(f_r(i,j))_{i,j\in[N]}$ is a Latin square. Each symbol occurs once in each row and column. For any two of these squares, each ordered pair of symbols occurs in exactly one cell when the squares are superimposed. Join distinct cells $x,y$ if $f_r(x)=f_r(y)$ for some $r$. The sets $f_r^{-1}(j)=\{x:f_r(x)=j\}$, $j\in[N]$, form a spread for each $r$. The resulting graph has parameters $L_c(N)$ \cite[Section~9.1.12]{BH}.

Write $\mathbf 1=(1,\ldots,1)^T$ for the all-one vector of the required length. For matrices of order $q$, let $J_q=\mathbf 1\mathbf 1^T$ and $I_q=(\delta_{ij})_{i,j\in[q]}$, where $\delta_{ii}=1$ and $\delta_{ij}=0$ for $i\ne j$. We omit the subscript when the order is clear. The subspace perpendicular to $\mathbf 1$ is $\mathbf 1^\perp=\{z:\mathbf 1^Tz=0\}$.

In a regular graph of degree $0<k<v-1$, the adjacency matrix has at least two distinct eigenvalues on $\mathbf1^\perp$. The graph is strongly regular if and only if there are exactly two distinct eigenvalues. The full spectrum gives $v$ as the sum of the multiplicities. If $r,s$ are the two eigenvalues on $\mathbf1^\perp$, then $\mu=k+rs$ and $\lambda=\mu+r+s$ \cite[Section~1.1.1]{BvM}. Substitution in the definition of $L_c(N)$ gives the following criterion.

\begin{proposition}\label{prop:spectrum}
Let $N\ge2$ and $1\le c\le N$. A graph on $N^2$ vertices has parameters $L_c(N)$ if and only if it is regular of degree $c(N-1)$ and every eigenvalue of its adjacency matrix on $\mathbf1^\perp$ belongs to $\{N-c,-c\}$.
\end{proposition}

For even $N$, put $S=J_{N^2}-2A$. On $\mathbf1^\perp$ we have $S=-2A$. Thus Proposition~\ref{prop:spectrum} gives parameters $L_{N/2}(N)$ if and only if $S\mathbf1=N\mathbf1$ and $S^2=N^2I_{N^2}$.

For a clique $C$ in a graph with parameters $L_c(N)$, Delsarte's bound gives $|C|\le 1-k/s=N$, where $s=-c$ is the least eigenvalue. If $|C|=N$, every vertex $x\notin C$ satisfies $|\Gamma(x)\cap C|=-\mu/s=c-1$ \cite[Proposition~1.1.7(ii)]{BvM}.

Let $n\ge 1$ and $p\ge 2$ be integers. Following Butson~\cite{Butson}, we call an $n\times n$ matrix $H$ a \emph{Butson Hadamard matrix} if its entries are $p$-th roots of unity and its rows are pairwise orthogonal. We denote the set of such matrices by
\[
\mathrm{BH}(n,p)=
\{H\in\mathbb C^{n\times n}: H_{ij}^{p}=1\ \text{for all }i,j,\
HH^*=nI_n\}.
\]
Each row has squared length $n$, and the columns are also pairwise orthogonal. For $p=2$, the entries are $\pm1$, so we obtain the real Hadamard matrices.

\subsection{Partitions of a complete graph into stars}\label{sec:stars}

Let $U$ be a set of $h\ge2$ vertices, let $m\ge1$, and write $K_U=(U,\binom U2)$. An ordered $m$-edge star $F=(c_F;\beta_{F,0},\ldots,\beta_{F,m-1})$ has center $c_F\in U$ and distinct leaves $\beta_{F,r}\in U\setminus\{c_F\}$ for $r\in[m]$. Its edge set is $E(F)=\{\{c_F,\beta_{F,r}\}:r\in[m]\}$. An \emph{$m$-star partition} of $K_U$ is a family $\mathcal S$ of such stars satisfying
\[
 \binom U2=\bigsqcup_{F\in\mathcal S} E(F).
\]
Thus each edge belongs to a unique star, in which one endpoint is the center and the other is a leaf. For $m=1$ either endpoint may be chosen as the center.

\begin{lemma}\label{thm:stars}
If $2m\mid h$, then $K_U$ has an $m$-star partition.
\end{lemma}

\begin{proof}
Identify $U$ with $\mathbb Z_{h-1}\cup\{\infty\}$. For each $i \ne \infty$, take the next $h/2-1$ vertices in cyclic order and then $\infty$ as leaves. Thus $\beta_{i,t}=i+t+1$ for $0\le t<h/2-1$ and $\beta_{i,h/2-1}=\infty$. The list for $i$ contains $j$ if and only if $j-i\in\{1,\ldots,h/2-1\}$. Since $h-1$ is odd, exactly one of $j-i$ and $i-j$ lies in this range. Each edge incident with $\infty$ occurs once as well.

Put $q=h/(2m)$. Dividing each list into $q$ consecutive groups of $m$ leaves gives the required partition
\[
 \mathcal S=\{(i;\beta_{i,km},\ldots,\beta_{i,km+m-1}):i\in\mathbb Z_{h-1},\ k\in[q]\}.\qedhere
\]
\end{proof}

The lemma applies in Theorem~\ref{thm:main} since $2m=2^a$ divides $h=2^d$.

\section{The construction}\label{sec:pairs}

\subsection{Vertices and edges}

Take $\Delta,H$ as in Theorem~\ref{thm:main} and any ordered $m$-star partition $\mathcal S$ of $K_U$, where $U=\mathbb F_{2^d}$ and $m=2^{a-1}$. Label the vertices of $\Delta$ by $X=[n]^2$ using its two orthogonal spreads. The new graph $\Gamma(\Delta,H,\mathcal S)$ has vertex set $V=U\times X\times U$.

For $\alpha,\beta\in U$, fix functions $\phi_{\alpha\beta}:U\to\mathbb F_2$ with $\phi_{\alpha\beta}=\phi_{\beta\alpha}$ and $\phi_{\alpha\alpha}=0$. We require
\begin{align}
 \sum_{s\in U}(-1)^{\phi_{\alpha\beta}(s)+\phi_{\alpha\gamma}(s)}
   &=h\delta_{\beta\gamma}
      &&(\alpha,\beta,\gamma\in U),\label{eq:phi-orth}\\
 \phi_{\alpha\beta}(s+\alpha+\beta)&=\phi_{\alpha\beta}(s)
      &&(\alpha,\beta,s\in U).\label{eq:phi-shift}
\end{align}
For fixed $\alpha$, \eqref{eq:phi-orth} says that $((-1)^{\phi_{\alpha\beta}(s)})_{\beta,s\in U}$ is a real Hadamard matrix with a constant row. Condition~\eqref{eq:phi-shift} will ensure that the enlarged rows and columns are cliques.

Since $d\ge2$, we can choose a nonzero $\mathbb F_2$-linear form $L:U\to\mathbb F_2$ with $L(1)=0$. For $\alpha\ne\beta$ put
\begin{equation}\label{eq:phi-field}
 \phi_{\alpha\beta}(s)=L\left(\frac{s}{\alpha+\beta}\right).
\end{equation}
For fixed $\alpha$, the coefficients $1/(\alpha+\beta)$ run through $U\setminus\{0\}$. If we assign coefficient zero to $\beta=\alpha$, the sum of two distinct functions is a nonzero linear form and therefore takes each value equally often. This proves \eqref{eq:phi-orth}. Equation~\eqref{eq:phi-shift} follows from $L(1)=0$. Any family satisfying the two conditions can be used below.

Put $p=2m=2^a$ and $\zeta=\exp(2\pi\mathrm i/p)$. For $x=(i,j)$ and $y=(k,l)$ in $X$, define the $p$-th root of unity
\begin{equation}\label{eq:G}
 z_{xy}=H_{ij}H_{kl}\overline{H_{il}H_{kj}}.
\end{equation}
For $F\in\mathcal S$ and $r\in[m]$ write $\phi_{F,r}=\phi_{c_F\beta_{F,r}}$. For $s,u\in U$ put
\begin{equation}\label{eq:Phi}
 \Phi_F(r,s,u)=
 \left\{\zeta^{j-r}(-1)^{\phi_{F,j}(s)+\phi_{F,r}(u)}:j\in[m]\right\}.
\end{equation}
This set contains exactly one root from each pair of opposite $p$-th roots of unity.

Write the two vertices as $v=(\alpha,x,s)$ and $w=(\beta,y,u)$, with the center first when $\alpha\ne\beta$. Define adjacency by
\begin{equation}\label{eq:between}
 v\sim_\Gamma w\quad\Longleftrightarrow\quad
 \begin{cases}
 x\sim_\Delta y, & \alpha=\beta,\\[2pt]
 z_{xy}\in\Phi_F(r,s,u), &
 \alpha=c_F,\ \beta=\beta_{F,r}.
 \end{cases}
\end{equation}
In the second case, the edge $\{\alpha,\beta\}$ determines $F\in\mathcal S$ and $r\in[m]$ uniquely, since the sets $E(F)$ partition $\binom U2$.

For $\alpha,s\in U$ put $V_{\alpha,s}=\{\alpha\}\times X\times\{s\}$. By \eqref{eq:between}, $x\mapsto(\alpha,x,s)$ is an isomorphism from $\Delta$ onto $\Gamma[V_{\alpha,s}]$. Thus $V=\bigsqcup_{\alpha,s\in U}V_{\alpha,s}$ gives the required $h^2$ induced copies of $\Delta$.

\subsection{Matrices for the proof}

The product in \eqref{eq:G} also occurs in Karabegov's formula for a unitary matrix \cite[Section~2]{Karabegov}.

\begin{lemma}\label{lem:G}
For any $p\ge2$ and $H\in\mathrm{BH}(n,p)$, let $G=(z_{xy})_{x,y\in X}$, where $X=[n]^2$ and the entries are given by \eqref{eq:G}. Then $G=G^T$ and $G\in\mathrm{BH}(n^2,p)$. Cells $x,y$ in a common row or column satisfy $G_{xy}=1$.
\end{lemma}

\begin{proof}
Symmetry and the assertions about the entries follow from \eqref{eq:G}. In the inner product of rows $(i,j)$ and $(r,t)$ of $G$, the factors $H_{kl}$ and $\overline{H_{kl}}$ cancel. The sums over $l$ and $k$ now separate. By the orthogonality of the rows and columns of $H$ we obtain
\begin{align*}
 (GG^*)_{(i,j),(r,t)}
 &=H_{ij}\overline{H_{rt}}
   \left(\sum_l\overline{H_{il}}H_{rl}\right)
   \left(\sum_k\overline{H_{kj}}H_{kt}\right)\\
 &=n^2\delta_{ir}\delta_{jt}.\qedhere
\end{align*}
\end{proof}

For $p=2m=2^a$ we replace each root $\zeta^b$ by a real matrix $T^b$. Write $e_i=(\delta_{ij})_{j\in[m]}$ for the $i$-th standard basis vector of $\mathbb R^m$. Define $T$ by $Te_i=e_{i+1}$ for $0\le i<m-1$ and $Te_{m-1}=-e_0$. Thus $T$ is a signed permutation matrix with $T^m=-I_m$ and $T^{-1}=T^T$. For $m=1$ we have $T=(-1)$.

\begin{lemma}\label{lem:real}
Let $p = 2^a$ and $G\in\mathrm{BH}(n,p)$ have rows and columns indexed by a set $X$ of size $n$. For $x,y\in X$, let $b_{xy}\in[p]$ be the unique integer with $\zeta^{b_{xy}}=G_{xy}$. On $[m]\times X$ define $K$ by $K_{(j,x),(i,y)}=(T^{b_{xy}})_{ji}$. Then $KK^T=K^TK=nI_{mn}$.
\end{lemma}

\begin{proof}
The minimal polynomial of $\zeta$ over $\mathbb Q$ is $z^m+1$ \cite[Section~13.6, Theorem~41]{DF}. Hence $1,\zeta,\ldots,\zeta^{m-1}$ form a basis of $\mathbb Q(\zeta)$ over $\mathbb Q$. In this basis multiplication by $\zeta$ has matrix $T$, since $\zeta^m=-1$. Multiplication by $\overline{\zeta^b}$ has matrix $T^{-b}=(T^b)^T$.

Thus the row identity $\sum_{y\in X}G_{xy}\overline{G_{x'y}}=n\delta_{xx'}$ becomes
\[
 \sum_{y\in X}T^{b_{xy}}(T^{b_{x'y}})^T=n\delta_{xx'}I_m.
\]
The $(j,j')$ entry on the left is the inner product of rows $(j,x)$ and $(j',x')$ of $K$. Thus $KK^T=nI_{mn}$, and $K^TK=nI_{mn}$ since $K$ is square.
\end{proof}

\section{Proof of Theorem~\ref{thm:main}}\label{sec:construction}

Put $S=J_{N^2}-2A(\Gamma)$ and $S_\Delta=J_{n^2}-2A(\Delta)$. By the criterion following Proposition~\ref{prop:spectrum}, it suffices to show that $S\mathbf1=N\mathbf1$ and $S^2=N^2I_{N^2}$.

We first partition $V$ into the sets $D_{\alpha,x}=\{\alpha\}\times\{x\}\times U$ for $\alpha\in U$ and $x\in X$. For each $D_{\alpha,x}$ define $h$ vectors $v_{\alpha\beta,x}\in\mathbb R^V$, $\beta\in U$, by
\[
 v_{\alpha\beta,x}(\gamma,y,s)
 =\frac{\delta_{\alpha\gamma}\delta_{xy}}{\sqrt h}(-1)^{\phi_{\alpha\beta}(s)}.
\]
The support of $v_{\alpha\beta,x}$ is $D_{\alpha,x}$, so vectors with different pairs $(\alpha,x)$ are orthogonal. For fixed $\alpha,x$, \eqref{eq:phi-orth} gives
\[
 \langle v_{\alpha\beta,x},v_{\alpha\gamma,x}\rangle
 =\frac1h\sum_{s\in U}(-1)^{\phi_{\alpha\beta}(s)+\phi_{\alpha\gamma}(s)}
 =\delta_{\beta\gamma}.
\]
Thus the $h^2n^2=|V|$ vectors form an orthonormal basis of $\mathbb R^V$.

On $D_{\alpha,x}$ the vector $v_{\alpha\alpha,x}$ is constant. The remaining $h-1$ vectors correspond to the edges incident with $\alpha$. For each $x\in X$, the edge $\{\alpha,\beta\}$ gives two vectors $v_{\alpha\beta,x}$ and $v_{\beta\alpha,x}$, one at each endpoint. For $\alpha\in U$ and $F=(c;\beta_0,\ldots,\beta_{m-1})\in\mathcal S$ put
\begin{align*}
 W_\alpha&=\operatorname{span}\{v_{\alpha\alpha,x}:x\in X\},\\
 W_F&=\operatorname{span}\{v_{c\beta_r,x},v_{\beta_r c,x}:r\in[m],\ x\in X\}.
\end{align*}
Since the sets $E(F)$ partition $\binom U2$, each basis vector occurs exactly once, even when several stars have the same center. Group the columns of the orthogonal matrix $Q=(v_{\alpha\beta,x})$ according to the decomposition
\[
 \mathbb R^V=\bigoplus_{\alpha\in U}W_\alpha\ \oplus\ \bigoplus_{F\in\mathcal S}W_F.
\]
For each $F$ list first the vectors $v_{c\beta_i,x}$ and then the vectors $v_{\beta_r c,y}$, with $(i,x)$ and $(r,y)$ in the same order on $[m]\times X$.

For equal first coordinates, $S_{(\alpha,x,s),(\alpha,y,u)}=(S_\Delta)_{xy}$. By \eqref{eq:phi-orth} with $\phi_{\alpha\alpha}=0$, for $\gamma,\eta\in U$ we obtain
\[
 \langle v_{\alpha\gamma,x},Sv_{\alpha\eta,y}\rangle
 =h(S_\Delta)_{xy}\delta_{\alpha\gamma}\delta_{\alpha\eta}.
\]

Now take $\{c,\beta_r\}\in E(F)$ and write $z_{xy}=\zeta^{b_{xy}}$ with $b_{xy}\in[p]$. Take $j\in[m]$ with $j\equiv r+b_{xy}\pmod m$ and put $\varepsilon=\zeta^{r+b_{xy}-j}\in\{1,-1\}$. Then $z_{xy}\zeta^r=\varepsilon\zeta^j$, so $T^{b_{xy}}e_r=\varepsilon e_j$ by the proof of Lemma~\ref{lem:real}. By \eqref{eq:Phi} and \eqref{eq:between}, $(c,x,s)$ and $(\beta_r,y,u)$ are adjacent if and only if $(-1)^{\phi_{F,j}(s)+\phi_{F,r}(u)}=\varepsilon$. Hence
\[
 S_{(c,x,s),(\beta_r,y,u)}
 =-\varepsilon(-1)^{\phi_{F,j}(s)+\phi_{F,r}(u)}.
\]
Applying \eqref{eq:phi-orth} to the sums over $s$ and $u$ separately gives
\[
 \langle v_{c\gamma,x},Sv_{\beta_r\eta,y}\rangle
 =-h\varepsilon\delta_{\gamma\beta_j}\delta_{\eta c}.
\]
Thus a nonzero entry requires $\gamma=\beta_j$ and $\eta=c$. Both $v_{c\beta_j,x}$ and $v_{\beta_r c,y}$ belong to $W_F$, even if $j\ne r$. For every star the entries between the two families therefore form the same matrix $-hK$, where $K_{(i,x),(r,y)}=(T^{b_{xy}})_{ir}$. By symmetry we obtain
\[
 Q^TSQ=
 \bigoplus_{\alpha\in U}hS_\Delta
 \ \oplus\ \bigoplus_{F\in\mathcal S}
 \left[-h\begin{pmatrix}0&K\\ K^T&0\end{pmatrix}\right].
\]
By Lemma~\ref{lem:G}, $G=(z_{xy})_{x,y\in X}\in\mathrm{BH}(n^2,p)$, so Lemma~\ref{lem:real} gives $KK^T=K^TK=n^2I_{mn^2}$. The parameters of $\Delta$ give $S_\Delta^2=n^2I_{n^2}$ and $S_\Delta\mathbf1=n\mathbf1$. Each summand has square $h^2n^2I$, so $S^2=N^2I_{N^2}$. We also have $S\mathbf1=N\mathbf1$, since $\mathbf1=\sqrt h\sum_{\alpha\in U}\sum_{x\in X}v_{\alpha\alpha,x}$. Hence $\Gamma$ has parameters $L_{N/2}(N)$.

For $i,j\in[n]$ and $s,t\in U$ define the rows and columns by
\begin{align*}
 R_{i,s}&=\{(\alpha,(i,j),s):\alpha\in U,\ j\in[n]\},\\
 C_{j,t}&=\{(\alpha,(i,j),\alpha+t):\alpha\in U,\ i\in[n]\},\\
 \mathcal R&=\{R_{i,s}:i\in[n],\ s\in U\},\\
 \mathcal C&=\{C_{j,t}:j\in[n],\ t\in U\}.
\end{align*}
Each family partitions $V$ into $N$ sets of size $N$. Moreover,
\[
 R_{i,s}\cap C_{j,t}=\{(s+t,(i,j),s)\}.
\]

Take distinct vertices $(\alpha,x,s)$ and $(\beta,y,u)$ in a common row or column. Then $x,y$ share a row or column of $\Delta$. We have $u=s$ in a common row and $u=s+\alpha+\beta$ in a common column. If $\alpha=\beta$, then $s=u$, so $x\ne y$ and $x\sim_\Delta y$.

If $\alpha\ne\beta$, then $z_{xy}=1$, so only $j=r$ can give $z_{xy}$ in \eqref{eq:Phi}. Thus adjacency is equivalent to $\phi_{\alpha\beta}(s)=\phi_{\alpha\beta}(u)$. This holds in a common row and follows from \eqref{eq:phi-shift} in a common column. Hence $\mathcal R$ and $\mathcal C$ are orthogonal spreads. This proves Theorem~\ref{thm:main}.

For a spread $\mathcal P$, write $E(\mathcal P)=\bigcup_{C\in\mathcal P}\binom{C}{2}$ for the edges inside its cliques.

\begin{proposition}\label{prop:delete}
Let $\Gamma=(V,E)$ have parameters $L_c(N)$, with $2\le c<N$, and let $\mathcal P_1,\ldots,\mathcal P_r$ be pairwise orthogonal spreads. For $1\le t\le\min\{r,c-1\}$, the graph
\[
 \Gamma_t=\left(V,\,E\setminus\bigcup_{i=1}^{t}E(\mathcal P_i)\right)
\]
has parameters $L_{c-t}(N)$. Each remaining specified spread is a spread of $\Gamma_t$, and these spreads are pairwise orthogonal.
\end{proposition}

\begin{proof}
The complement $\overline\Gamma$ has parameters $L_{N+1-c}(N)$ \cite[Section~1.1.2]{BvM}. In $\overline\Gamma$ the cliques of $\mathcal P_1$ are sets of $N$ pairwise nonadjacent vertices. Joining all pairs in each set gives parameters $L_{N+2-c}(N)$ by Brouwer and Haemers \cite[Proposition~9.1.7]{BH}. Taking the complement again gives $L_{c-1}(N)$. A clique in any other specified spread meets each deleted clique once and retains all its edges. Repeating the argument proves the statement for $t$ spreads.
\end{proof}

\begin{corollary}\label{cor:delete}
Let $\Gamma=(V,E)$ be the graph in Theorem~\ref{thm:main}, with row spread $\mathcal R$ and column spread $\mathcal C$. Then $(V,E\setminus E(\mathcal R))$ has parameters $L_{N/2-1}(N)$, and $(V,E\setminus(E(\mathcal R)\cup E(\mathcal C)))$ has parameters $L_{N/2-2}(N)$.
\end{corollary}

\begin{proof}
Since $N=hn\ge16$, Proposition~\ref{prop:delete} applies to both spreads. For $c=N/2-t$, the definition of $L_c(N)$ also gives $\lambda-\mu=N-2c=2t$ after $t$ deletions.
\end{proof}

\section{Iteration of the construction}\label{sec:iteration}

\begin{proof}[Proof of Theorem~\ref{thm:iterate}]
Put $R_0=[n]$ and $R_{j+1}=R_j\times U$, so $|R_j|=n_j$. At step $j$ the two spreads of the base graph $\Delta_j$ identify its vertex set with $X_j=R_j^2$. We index the rows and columns of $H_j$ by $R_j$.

Choose an $m$-star partition $\mathcal S_j$ of $K_U$. By Theorem~\ref{thm:main}, the graph $\Delta_{j+1}=\Gamma(\Delta_j,H_j,\mathcal S_j)$ on $U\times X_j\times U$ has parameters $L_{n_{j+1}/2}(n_{j+1})$. Its row and column spreads identify this vertex set with $X_{j+1}=R_{j+1}^2$ via
\[
 (\alpha,(i,k),s)\longmapsto\bigl((i,s),(k,\alpha+s)\bigr).
\]
By \eqref{eq:between}, $x\mapsto(0,x,0)$ embeds $\Delta_j$ as an induced subgraph of $\Delta_{j+1}$.

Take $L$ as in \eqref{eq:phi-field} and put $W=((-1)^{L(st)})_{s,t\in U}$. For $s\ne s'$ the linear form $t\mapsto L((s+s')t)$ is nonzero, so $WW^T=hI_h$. Define the next matrix by the tensor product $H_{j+1}=H_j\otimes W$, with rows and columns indexed by $R_{j+1}=R_j\times U$. Its entries are $2^a$-th roots of unity and
\[
 H_{j+1}H_{j+1}^*=(H_jH_j^*)\otimes(WW^T)=n_{j+1}I_{n_{j+1}}.
\]
Thus $H_{j+1}\in\mathrm{BH}(n_{j+1},2^a)$ with $n_{j+1}=hn_j$.

We use $\Delta_{j+1}$ on $X_{j+1}$ as the next base graph, with both spreads intact. The first coordinates still range over $U$, so we may take $\mathcal S_{j+1}=\mathcal S_j$ or choose any other $m$-star partition of $K_U$.
\end{proof}

In array coordinates the embedding $(i,k)\mapsto((i,0),(k,0))$ preserves equality of row indices and of column indices. For each fixed $t\in\{0,1,2\}$, the graphs obtained by $t$ deletions therefore form a sequence of induced subgraphs for $j\ge1$. The sequence includes $j=0$ whenever $t<n_0/2$.

For an example with eighth roots of unity, take $n_0=4$. Join distinct cells $(i,j),(k,l)\in[4]^2$ if $i=k$ or $j=l$. Using the row and column maps gives $L_2(4)=(16,6,2,2)$, with the rows and columns as orthogonal spreads. With $\zeta=\exp(2\pi\mathrm i/8)$, take
\[
 H_0=\begin{pmatrix}
 1&1&1&1\\
 1&-1&\zeta&-\zeta\\
 1&1&-1&-1\\
 1&-1&-\zeta&\zeta
 \end{pmatrix}.
\]
Direct multiplication gives $H_0H_0^*=4I_4$, so $H_0\in\mathrm{BH}(4,8)$. For $a=3$ and $h=8$, the first step has $N=32$. The three graphs on $32^2=1024$ vertices have parameters
\begin{center}
\begin{tabular}{c|r|r|r|r}
 $t$ & $v$ & $k$ & $\lambda$ & $\mu$\\ \hline
 0 & 1024 & 496 & 240 & 240\\
 1 & 1024 & 465 & 212 & 210\\
 2 & 1024 & 434 & 186 & 182
\end{tabular}
\end{center}
Iteration gives graphs with parameters $L_{2\cdot8^j}(4\cdot8^j)$ and two orthogonal spreads at every step $j\ge 0$.

In Section~\ref{sec:examples} we start with $n_0=6$ and take $h=4$ and $m=2$. Theorem~\ref{thm:iterate} gives parameters $L_{3\cdot4^j}(6\cdot4^j)$ at each step $j\ge 0$. The table lists the parameters after $t$ deletions. To pass from $576$ to $9216$ vertices, we use the graph with $j=1$ and $t=0$ as the base graph. Both $\mathcal S_0$ and $\mathcal S_1$ partition the six edges of $K_{\mathbb F_4}$ into three $2$-edge stars.
\begin{center}
\small
\begin{tabular}{c|r|r|r|r|r}
 $j$ & $t$ & $v$ & $k$ & $\lambda$ & $\mu$\\ \hline
 1 & 0 & 576 & 276 & 132 & 132\\
 1 & 1 & 576 & 253 & 112 & 110\\
 1 & 2 & 576 & 230 & 94 & 90\\ \hline
 2 & 0 & 9216 & 4560 & 2256 & 2256\\
 2 & 1 & 9216 & 4465 & 2164 & 2162\\
 2 & 2 & 9216 & 4370 & 2074 & 2070
\end{tabular}
\end{center}

\section{Construction of a $(576,230,94,90)$ graph}\label{sec:examples}

Let $\Delta$ be the Latin square graph of the addition table of $C_6=\mathbb Z/6\mathbb Z$. Distinct vertices $(i,j),(k,l)\in X=C_6^2$ are adjacent if and only if $i=k$, $j=l$ or $i+j=k+l$ in $C_6$. The graph has parameters $L_3(6)=(36,15,6,6)$. Its rows $\{i\}\times C_6$ and columns $C_6\times\{j\}$ form two orthogonal spreads.

With the elements of $C_6$ in the order $0,\ldots,5$, take
\[
 H_0=\begin{pmatrix}
 \mathrm i&1&1&1&1&1\\
 1&\mathrm i&1&-1&-1&1\\
 1&1&\mathrm i&1&-1&-1\\
 1&-1&1&\mathrm i&1&-1\\
 1&-1&-1&1&\mathrm i&1\\
 1&1&-1&-1&1&\mathrm i
 \end{pmatrix}.
\]
Direct multiplication gives $H_0H_0^*=6I_6$, so $H_0\in\mathrm{BH}(6,4)$.

Take $a=d=2$ and $U=\mathbb F_4=\{0,1,\omega,1+\omega\}$, where $\omega^2=1+\omega$. In \eqref{eq:phi-field} use the trace $L(x+y\omega)=y$ for $x,y\in\mathbb F_2$. For $\mathcal S=\{F_0,F_1,F_2\}$ in Figure~\ref{fig:star-adjacency}, we obtain Table~\ref{tab:phi-example} from the following values of $\phi_{F,r}$.
\[
 \begin{array}{lcc|cccc}
 F & r & \phi_{F,r}(s) & s=0 & s=1 & s=\omega & s=1+\omega\\ \hline
 F_0=(0;1,1+\omega) & 0 & \phi_{0,1}(s)        & 0&0&1&1\\
                     & 1 & \phi_{0,1+\omega}(s) & 0&1&1&0\\ \hline
 F_1=(1;\omega,1+\omega) & 0 & \phi_{1,\omega}(s)   & 0&1&1&0\\
                          & 1 & \phi_{1,1+\omega}(s) & 0&1&0&1\\ \hline
 F_2=(\omega;0,1+\omega) & 0 & \phi_{\omega,0}(s)        & 0&1&0&1\\
                          & 1 & \phi_{\omega,1+\omega}(s) & 0&0&1&1
 \end{array}
\]
\begingroup
\setlength{\intextsep}{2pt}
\setlength{\abovecaptionskip}{4pt}
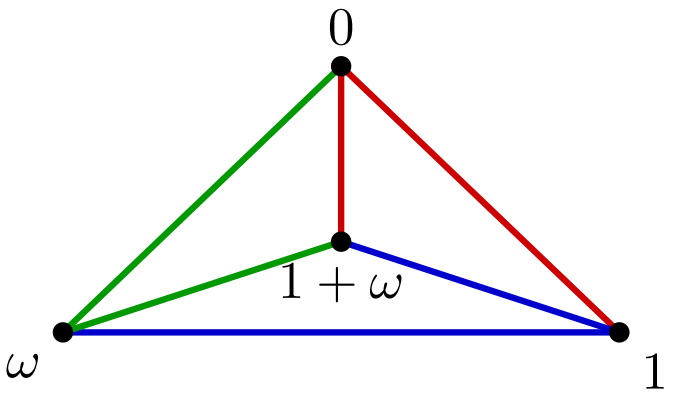
\begin{figure}[H]
\centering
\begin{tikzpicture}[scale=0.8,font=\small,line width=1pt]
 \coordinate (zero) at (0,2.2);
 \coordinate (one) at (2.3,0);
 \coordinate (omega) at (-2.3,0);
 \coordinate (sum) at (0,0.75);
 \draw[red!80!black,very thick] (zero) -- (one);
 \draw[red!80!black,very thick] (zero) -- (sum);
 \draw[blue!80!black,very thick] (one) -- (omega);
 \draw[blue!80!black,very thick] (one) -- (sum);
 \draw[green!60!black,very thick] (omega) -- (zero);
 \draw[green!60!black,very thick] (omega) -- (sum);
 \fill (zero) circle (2.4pt);
 \fill (one) circle (2.4pt);
 \fill (omega) circle (2.4pt);
 \fill (sum) circle (2.4pt);
 \node[above] at (zero) {$0$};
 \node[below right] at (one) {$1$};
 \node[below left] at (omega) {$\omega$};
 \node[below] at (sum) {$1+\omega$};
\end{tikzpicture}
\caption{The partition of $K_U$ into $F_0$ (red), $F_1$ (blue) and $F_2$ (green).}
\label{fig:star-adjacency}
\end{figure}
\begin{table}[H]
\centering
\footnotesize
\setlength{\tabcolsep}{2.5pt}
\caption{The sets $\Phi_F(r,s,u)$ from \eqref{eq:Phi} for the stars in $\mathcal S$.}\label{tab:phi-example}
\begin{tabular}{cc|cc|cc|cc}
\hline
& & \multicolumn{2}{c|}{$F_0$} & \multicolumn{2}{c|}{$F_1$}
  & \multicolumn{2}{c}{$F_2$}\\
$s$ & $u$ & $r=0$ & $r=1$ & $r=0$ & $r=1$ & $r=0$ & $r=1$\\
\hline
$s=0$ & $u=0$ & $\{1,\mathrm i\}$ & $\{1,-\mathrm i\}$ & $\{1,\mathrm i\}$ & $\{1,-\mathrm i\}$ & $\{1,\mathrm i\}$ & $\{1,-\mathrm i\}$ \\
$s=0$ & $u=1$ & $\{1,\mathrm i\}$ & $\{-1,\mathrm i\}$ & $\{-1,-\mathrm i\}$ & $\{-1,\mathrm i\}$ & $\{-1,-\mathrm i\}$ & $\{1,-\mathrm i\}$ \\
$s=0$ & $u=\omega$ & $\{-1,-\mathrm i\}$ & $\{-1,\mathrm i\}$ & $\{-1,-\mathrm i\}$ & $\{1,-\mathrm i\}$ & $\{1,\mathrm i\}$ & $\{-1,\mathrm i\}$ \\
$s=0$ & $u=1+\omega$ & $\{-1,-\mathrm i\}$ & $\{1,-\mathrm i\}$ & $\{1,\mathrm i\}$ & $\{-1,\mathrm i\}$ & $\{-1,-\mathrm i\}$ & $\{-1,\mathrm i\}$ \\
\hline
$s=1$ & $u=0$ & $\{1,-\mathrm i\}$ & $\{-1,-\mathrm i\}$ & $\{-1,-\mathrm i\}$ & $\{-1,\mathrm i\}$ & $\{-1,\mathrm i\}$ & $\{1,\mathrm i\}$ \\
$s=1$ & $u=1$ & $\{1,-\mathrm i\}$ & $\{1,\mathrm i\}$ & $\{1,\mathrm i\}$ & $\{1,-\mathrm i\}$ & $\{1,-\mathrm i\}$ & $\{1,\mathrm i\}$ \\
$s=1$ & $u=\omega$ & $\{-1,\mathrm i\}$ & $\{1,\mathrm i\}$ & $\{1,\mathrm i\}$ & $\{-1,\mathrm i\}$ & $\{-1,\mathrm i\}$ & $\{-1,-\mathrm i\}$ \\
$s=1$ & $u=1+\omega$ & $\{-1,\mathrm i\}$ & $\{-1,-\mathrm i\}$ & $\{-1,-\mathrm i\}$ & $\{1,-\mathrm i\}$ & $\{1,-\mathrm i\}$ & $\{-1,-\mathrm i\}$ \\
\hline
$s=\omega$ & $u=0$ & $\{-1,-\mathrm i\}$ & $\{-1,\mathrm i\}$ & $\{-1,\mathrm i\}$ & $\{1,\mathrm i\}$ & $\{1,-\mathrm i\}$ & $\{-1,-\mathrm i\}$ \\
$s=\omega$ & $u=1$ & $\{-1,-\mathrm i\}$ & $\{1,-\mathrm i\}$ & $\{1,-\mathrm i\}$ & $\{-1,-\mathrm i\}$ & $\{-1,\mathrm i\}$ & $\{-1,-\mathrm i\}$ \\
$s=\omega$ & $u=\omega$ & $\{1,\mathrm i\}$ & $\{1,-\mathrm i\}$ & $\{1,-\mathrm i\}$ & $\{1,\mathrm i\}$ & $\{1,-\mathrm i\}$ & $\{1,\mathrm i\}$ \\
$s=\omega$ & $u=1+\omega$ & $\{1,\mathrm i\}$ & $\{-1,\mathrm i\}$ & $\{-1,\mathrm i\}$ & $\{-1,-\mathrm i\}$ & $\{-1,\mathrm i\}$ & $\{1,\mathrm i\}$ \\
\hline
$s=1+\omega$ & $u=0$ & $\{-1,\mathrm i\}$ & $\{1,\mathrm i\}$ & $\{1,-\mathrm i\}$ & $\{-1,-\mathrm i\}$ & $\{-1,-\mathrm i\}$ & $\{-1,\mathrm i\}$ \\
$s=1+\omega$ & $u=1$ & $\{-1,\mathrm i\}$ & $\{-1,-\mathrm i\}$ & $\{-1,\mathrm i\}$ & $\{1,\mathrm i\}$ & $\{1,\mathrm i\}$ & $\{-1,\mathrm i\}$ \\
$s=1+\omega$ & $u=\omega$ & $\{1,-\mathrm i\}$ & $\{-1,-\mathrm i\}$ & $\{-1,\mathrm i\}$ & $\{-1,-\mathrm i\}$ & $\{-1,-\mathrm i\}$ & $\{1,-\mathrm i\}$ \\
$s=1+\omega$ & $u=1+\omega$ & $\{1,-\mathrm i\}$ & $\{1,\mathrm i\}$ & $\{1,-\mathrm i\}$ & $\{1,\mathrm i\}$ & $\{1,\mathrm i\}$ & $\{1,-\mathrm i\}$ \\
\hline
\end{tabular}
\end{table}
\endgroup

By Corollary~\ref{cor:delete}, deleting the edges of both spreads from $\Gamma(\Delta,H_0,\mathcal S)$ gives the required graph.

\subsection{Enumeration up to isomorphism}

McKay and Spence \cite[Section~3]{MS} classified the $32548$ strongly regular graphs with parameters $(36,15,6,6)$ up to isomorphism. We found that exactly $12$ of these graphs admit a pair of orthogonal spreads. These are precisely the Latin square graphs of order six. By Proposition~\ref{prop:delete}, deleting the edges of both spreads leaves six disjoint cliques of size six. Each clique meets every row and column once, so assigning a distinct symbol to each clique recovers a Latin square.

Call two matrices equivalent if one is obtained from the other by permuting rows and columns and by multiplying rows and columns by fourth roots of unity. Every matrix in $\mathrm{BH}(6,4)$ is equivalent to $H_0$  \cite[Section~2]{Sz}.
The multiplicative factors cancel in $H_{ij}H_{kl}\overline{H_{il}H_{kj}}$, while the permutations can be implemented by relabelling the array of the base graph.

With $H_0$ and $\mathcal S$ fixed, we enumerated all possible array labellings obtained from pairs of orthogonal spreads in the base graphs. After deleting the edges of both resulting spreads, we tested the graphs for isomorphism using \textit{nauty} \cite{MP}.
We found no pair of isomorphic graphs obtained from non-isomorphic base graphs.

Table~\ref{tab:automorphisms} summarizes the results according to the base graph and the order of the full automorphism group.

\begin{table}[!ht]
\centering
\caption{Numbers of $(576,230,94,90)$ graphs by base graph and by automorphism group order. Blank entries are zero.}\label{tab:automorphisms}
\begin{tabular}{l*{12}{r}}
\hline
 & \multicolumn{11}{c}{$|\mathrm{Aut}(\Gamma)|$} & \\
\cline{2-12}
Base & 3 & 6 & 9 & 12 & 15 & 18 & 24 & 30 & 36 & 72 & 360 & Total\\
\hline
$\mathbb Z/6\mathbb Z$ & $48$ & $20$ & $2$ & $2$ &  & $4$ &  &  & $2$ &  &  & $78$\\
$S_3$ & $12$ & $14$ &  & $1$ &  & $3$ &  &  & $3$ &  &  & $33$\\
\texttt{B03} & $158$ & $38$ & $4$ & $3$ &  & $5$ &  &  & $1$ &  &  & $209$\\
\texttt{B04} & $316$ & $80$ & $2$ & $4$ &  & $12$ &  &  & $4$ &  &  & $418$\\
\texttt{B05} & $3160$ & $156$ &  & $8$ &  &  &  &  &  &  &  & $3324$\\
\texttt{B06} & $508$ & $62$ &  & $4$ &  &  &  &  &  &  &  & $574$\\
\texttt{B07} & $1020$ & $108$ & $8$ & $6$ &  & $10$ &  &  & $2$ &  &  & $1154$\\
\texttt{B08} & $87$ & $30$ & $7$ & $4$ & $3$ & $9$ & $2$ & $1$ & $2$ & $1$ & $1$ & $147$\\
\texttt{B09} & $1028$ & $100$ &  & $8$ &  &  &  &  &  &  &  & $1136$\\
\texttt{B10} & $1550$ & $130$ &  & $18$ &  &  & $4$ &  &  &  &  & $1702$\\
\texttt{B11} & $1050$ & $60$ &  &  &  &  &  &  &  &  &  & $1110$\\
\texttt{B12} & $32$ & $13$ &  &  &  & $9$ &  &  &  &  &  & $54$\\
\hline
Total & $8969$ & $811$ & $23$ & $58$ & $3$ & $52$ & $6$ & $1$ & $14$ & $1$ & $1$ & $9939$\\
\hline
\end{tabular}
\end{table}

In the enumeration above, we used the same graph $\Delta$ for every $\alpha\in U$ and the same matrix $H$ for every $F\in\mathcal S$. Both restrictions can be relaxed without changing the parameters.

For each $\alpha\in U$, choose independently a graph $\Delta_\alpha=(X,E_\alpha)$ with parameters $L_{n/2}(n)$, whose rows and columns form two orthogonal spreads. For each $F\in\mathcal S$, choose independently a matrix $H_F\in\mathrm{BH}(n,2^a)$. For $x=(i,j)$ and $y=(k,l)$ replace $z_{xy}$ in \eqref{eq:G} by
\[
z^{(F)}_{xy}=(H_F)_{ij}(H_F)_{kl}
\overline{(H_F)_{il}(H_F)_{kj}},
\]
and replace \eqref{eq:between} by
\[
(\alpha,x,s)\sim(\beta,y,u)\quad\Longleftrightarrow\quad
\begin{cases}
	x\sim_{\Delta_\alpha}y,&\alpha=\beta,\\[2pt]
	z^{(F)}_{xy}\in\Phi_F(r,s,u),&
	\alpha=c_F,\ \beta=\beta_{F,r},
\end{cases}
\]
with the center first as in \eqref{eq:between}. In the proof of Theorem~\ref{thm:main}, the matrix of $S$ on $W_\alpha$ is now $h(J_{n^2}-2A(\Delta_\alpha))$. On $W_F$ we apply Lemma~\ref{lem:real} to $G_F=(z^{(F)}_{xy})_{x,y\in X}$. The proof for $\mathcal R$ and $\mathcal C$ is unchanged, so deleting both spreads again gives parameters $L_{N/2-2}(N)$. We use this extension only for enumeration. The recursive construction of Theorem~\ref{thm:iterate} continues to use a single base graph and a single matrix at each step.

A partial enumeration using the extended construction gave more than $10^{5}$ pairwise non-isomorphic graphs with parameters $(576,230,94,90)$. An exhaustive enumeration was not attempted.

\end{document}